\documentclass[reqno,11pt,a4paper,fleqn]{amsart}
\usepackage[T1]{fontenc}
\usepackage{mlmodern}
\usepackage{etoolbox}
\makeatletter
\patchcmd{\@setauthors}{\MakeUppercase{\authors}}{\normalsize\scshape\authors}{}{}
\patchcmd{\@settitle}{\bfseries}{\Large\scshape}{}{}
\patchcmd{\@settitle}{\uppercasenonmath\@title}{}{}{}
\makeatother
\usepackage[utf8]{inputenc}  
\usepackage[english]{babel}
\usepackage{amssymb}
\usepackage{xcolor}
\newcommand{\abs}[1]{{\left|#1\right|}}
\usepackage{microtype}
\usepackage{tikz}
\usepackage[section]{placeins}
\numberwithin{equation}{section}
\newcommand{\norm}[1]{\left\lVert#1\right\rVert}
\newcommand{\R}{\mathbb R}
\newcommand{\Sph}{\mathbb S^{N-1}}
\newcommand{\A}{\mathcal A}
\newcommand{\E}{\mathcal E}
\newcommand{\I}{\mathcal I}

\newcommand{\Hn}{\mathcal H^{N-1}}
\newcommand{\dd}{\,\mathrm d}
\theoremstyle{plain}
\newtheorem{theorem}{Theorem}[section]
\newtheorem{proposition}[theorem]{Proposition}
\newtheorem{lemma}[theorem]{Lemma}
\newtheorem{remark}[theorem]{Remark}
\newtheorem{corollary}[theorem]{Corollary}
\usepackage[colorlinks=true, citecolor=blue, linkcolor=blue, pagebackref=true]{hyperref}
\usepackage{amsrefs}

\title{Kohler-Jobin inequalities \\ for the Monge--Ampère operator}
\author{Francesco Della Pietra}
\author{Alba Lia Masiello}
\author{Carlo Nitsch}
\author{Francesco Salerno}
\author{Cristina Trombetti}

\address[F.~Della Pietra, A.~L.~Masiello, C.~Nitsch, C.~Trombetti]{Università degli Studi di Napoli Federico II, Dipartimento di Matematica e Applicazioni ``R.~Caccioppoli'', Via Cintia, Complesso Universitario Monte S.~Angelo, 80126 Napoli, Italy.}
\email{f.dellapietra@unina.it, albalia.masiello@unina.it, \newline \phantom{Email addresse:} c.nitsch@unina.it, cristina@unina.it}

\address[F.~Salerno]{Mathematical and Physical Sciences for Advanced Materials and Technologies, Scuola Superiore Meridionale, Via Mezzocannone 4, 80134 Napoli, Italy.}
\email{f.salerno@ssmeridionale.it}

\date{}

\begin{document}

\begin{abstract}
We prove that ellipsoids maximize the Monge--Ampère eigenvalue among bounded convex domains with prescribed Monge--Ampère torsional rigidity. The same result holds for the best constants $\Lambda_q$, for every $1<q\le\infty$, in the Sobolev-type inequality for the Monge--Ampère operator. To achieve this result, we desymmetrize, and then convexify, an extremal of the ball along the torsion sublevel sets of the domain. In this way we find an admissible test function on an open bounded convex set $\Omega$ that allows us to compare the eigenvalues. 
\end{abstract}
\maketitle
\pagestyle{plain}
\bigskip
\begin{center}
\begin{minipage}{.85\textwidth}
\tableofcontents
\end{minipage}
\end{center}

\section{Introduction}%\label{sec:intro}
Let $N\ge2$ and let $\Omega\subset\R^N$ be a nonempty, bounded open convex set. The torsion function $u_\Omega$ and the Monge--Ampère eigenvalue $\sigma_1(\Omega)$ are determined by
\begin{align}
\det \nabla^2u_\Omega&=1 &&\text{in }\Omega,
&u_\Omega&=0 &&\text{on }\partial\Omega,\label{eq:torsion}\\
\det \nabla^2\psi_1&=\sigma_1(\Omega)(-\psi_1)^N &&\text{in }\Omega,
&\psi_1&=0 &&\text{on }\partial\Omega.\label{eq:eigen}
\end{align}
Here $u_\Omega$ and $\psi_1$ are convex and continuous functions on $\overline\Omega$. Moreover they are negative and smooth in $\Omega$. {Set
\[
\A(\Omega)=\{u\in C(\overline\Omega):u\text{ is convex},\ u=0\text{ on }\partial\Omega,\ u\not\equiv0\}.
\]
}
The eigenvalue can also be expressed as
\begin{equation*}
    \sigma_1(\Omega)=\inf_{v\in \mathcal A(\Omega)}\frac{\displaystyle{\int_\Omega (-v) \det \nabla^2v\dd x}}{\displaystyle{\int_\Omega (-v)^{N+1}\dd x}}.
\end{equation*}
In order to {solve} equations \eqref{eq:torsion} and \eqref{eq:eigen} on every convex set, {and to allow non-smooth competitors $v$ in the quotients above, $\det \nabla^2$ has} to be understood in the Alexandrov sense (see Section \ref{sec:prelim} for more details).

{The torsional rigidity is}
\[
T(\Omega)=\int_\Omega(-u_\Omega)\dd x=\sup_{v \in \mathcal A(\Omega)}\frac{\displaystyle{\left(\int_\Omega -v\dd x\right)^{\frac{N+1}{N}} }}{\displaystyle{\left(\int_\Omega (-v) \det \nabla^2v\dd x\right)^\frac{1}{N}}}.
\]

{Inequalities involving principal frequency and torsional rigidity have a long history. When the operator is the standard Dirichlet Laplacian, P\'olya and Szeg\H{o} \cite{PS51} conjectured that, among planar domains with given torsional rigidity, the disk minimizes the first eigenvalue. The conjecture was proved by Kohler-Jobin \cite{KJ78}, who introduced for this purpose a new rearrangement technique, based on replacing the level sets of the eigenfunction by balls having the same torsional rigidity. Since, by the Saint-Venant inequality, balls maximize the torsional rigidity at fixed volume, the Kohler-Jobin inequality implies the Faber--Krahn inequality. The technique was later revisited by Brasco \cite{Br14}, who extended it to the $p$-Laplacian and to more general Sobolev--Poincar\'e constants.}

{The aim of the present paper is to obtain an analogue of the Kohler-Jobin inequality for the Monge--Ampère operator, %an optimization result for a suitable scaling invariant product of $\sigma_1(\Omega)$ and $T(\Omega)$. 
focusing on the problem of optimizing $\sigma_1(\Omega)$ among sets of given torsional rigidity. 
 First, i}t is important to observe that the Monge--Ampère operator is invariant under volume preserving affine transformations: if $\Phi$ is such a transformation, then $\sigma_1(\Omega)=\sigma_1(\Phi(\Omega))$ and $T(\Omega)=T(\Phi(\Omega))$. 
In particular, this implies that the {Monge--Amp\`ere} eigenvalue of a ball coincides with the one of any ellipsoid having the same measure, and the same holds for $T(\Omega)$.
These considerations were already taken into account in \cite{BNT09}, where the authors proved that if $\Omega\subset \mathbb{R}^N$ is a smooth, bounded, strictly convex, open set and $\mathcal{E}(\Omega)$ is an ellipsoid satisfying $\abs{\Omega}=\abs{\mathcal{E}(\Omega)}$, it holds
\begin{equation*}
    \sigma_1(\Omega) \leqslant \sigma_1(\mathcal{E}(\Omega)),\quad T(\Omega) \geqslant \frac{|\Omega|^{\frac{N+2}{N}}}{(N+2)\,\omega_N^{\frac{2}{N}}}= T(\mathcal{E}(\Omega)),
  \end{equation*}
where equality holds if and only if $\Omega$ is an ellipsoid. {Hence, for the Monge--Amp\`ere operator, both the Faber--Krahn and the Saint-Venant inequalities hold in the opposite direction with respect to the Laplacian case, and the optimal sets are ellipsoids instead of balls.} In the last inequality the explicit expression of the torsional rigidity on a ball $B_R$ of radius $R>0$ is used:
\begin{equation*}
u_{B_R}(x)=\frac{|x|^2-R^2}{2},
\qquad T(B_R)=\frac{\omega_N R^{N+2}}{N+2}.
\end{equation*}

Let us denote by $B_\Omega$ the ball centered at the origin with $T(B_\Omega)=T(\Omega)$. Our main theorem can be stated as follows.
\begin{theorem}\label{thm:KJ}
For every bounded open convex set $\Omega$,
\begin{equation}\label{eq:KJ}
\sigma_1(\Omega)\le\sigma_1(B_\Omega).
\end{equation}
Equality holds if and only if $\Omega$ is an ellipsoid.
\end{theorem}
Equivalently, \eqref{eq:KJ} can be written in a scaling invariant form as follows
\[
\sigma_1(\Omega)T(\Omega)^{\frac{2N}{N+2}}
\le \sigma_1(B)T(B)^{\frac{2N}{N+2}},
\]
 for every ball $B$.
 
{Theorem~\ref{thm:KJ} is the Monge--Amp\`ere counterpart of the classical Kohler-Jobin inequality: as for the Faber--Krahn and Saint-Venant inequalities, the direction is reversed, and at fixed torsional rigidity ellipsoids maximize the eigenvalue. Moreover, as in the Laplacian case, \eqref{eq:KJ} is stronger than the Faber--Krahn type inequality: since $|\Omega|\le|B_\Omega|$, it implies $\sigma_1(\Omega)\le\sigma_1(\mathcal E(\Omega))$ for every bounded open convex set (see Corollary~\ref{cor:GS}).}

For the sake of completeness, we recall that {other optimization results for these fully nonlinear operators are available in the literature. Apart from \cites{BNT09,BNT11}, much earlier Tso \cite{Tso89} proved that, among convex sets with fixed $(N-1)$-th quermassintegral, $\sigma_1$ is minimized and $T$ is maximized by balls (rather than by ellipsoids), extending the two-dimensional result for the torsional rigidity due to Talenti \cite{Ta81}. We stress that in all these results the constraint is a geometric quantity (the volume or a quermassintegral), whereas in Theorem~\ref{thm:KJ} the constraint is the torsional rigidity, which is itself defined through a Monge--Amp\`ere equation. For this reason, rearrangements at fixed geometric quantities cannot be applied directly.}

Theorem \ref{thm:KJ} is a particular case of a family of inequalities. Write $M_u$ for the Monge--Ampère measure of $u$; for smooth $u$, $\dd M_u=\det \nabla^2u\dd x$. Given $1\le q\le\infty$, let us define
\begin{equation}\label{eq:quotient}
\begin{aligned}
&\E_\Omega(u)=\int_\Omega(-u)\dd M_u,\\
&\Lambda_q(\Omega)=\inf_{u\in\A(\Omega)} {R_q(u),\qquad R_q(u)=}\frac{\E_\Omega(u)}{\|u\|_{L^q(\Omega)}^{N+1}}.
\end{aligned}
\end{equation}
Thus $\Lambda_q$ is the best constant in the Sobolev-type inequality
$\Lambda_q\|u\|_{L^q}^{N+1}\le\E_\Omega(u)$.
 We observe that
\[
\Lambda_1(\Omega)=T(\Omega)^{-N},
\qquad \Lambda_{N+1}(\Omega)=\sigma_1(\Omega),
\]
(see Proposition \ref{prop:var}). Then, Theorem \ref{thm:KJ} can be generalized for every $1<q\leq+\infty$, as stated below.

\begin{theorem}\label{thm:q}
{Let $1<q\le\infty$ and let $\Omega$ be an open, bounded convex set. Then}
\begin{equation*}
\Lambda_q(\Omega)\le\Lambda_q(B_\Omega).
\end{equation*}
Equality holds if and only if $\Omega$ is an ellipsoid.
\end{theorem}
{
Equivalently, setting
\[
\beta_q=\frac{N}{N+2}\left(1+\frac{N+1}{q}\right),
\]
with the convention $1/\infty=0$, Theorem \ref{thm:q} states that for every ball $B$ we have
\begin{equation}\label{eq:q}
\Lambda_q(\Omega)T(\Omega)^{\beta_q}
\le\Lambda_q(B)T(B)^{\beta_q}.
\end{equation}
}

Theorem~\ref{thm:KJ} is the case $q=N+1$ of Theorem \ref{thm:q}. {For $q=1$ the product $\Lambda_1T^N$ is identically $1$, so \eqref{eq:q} is trivial. The product in \eqref{eq:q} is invariant under affine transformations (see Proposition~\ref{prop:var}); in particular, all ellipsoids give the same value. The constants $\Lambda_q$ have also been studied at fixed volume in \cite{GS}, for $1\le q\le N+1$; Theorem~\ref{thm:q} extends that result to every $q>N+1$ (see Corollary~\ref{cor:GS}).}

{
\paragraph{The construction.}
The idea of the proof of Theorem~\ref{thm:q} (and hence of Theorem~\ref{thm:KJ}) is, in some sense, dual to the one of Kohler-Jobin. Fix $1<q<\infty$; the case $q=\infty$ then follows by letting $q\to\infty$ (see Section~\ref{sec:conclusion}). Let $U$ be an extremal for $\Lambda_q(B_\Omega)$. To prove \eqref{eq:q}, it is enough to find $v\in\A(\Omega)$ such that
\[
\E_\Omega(v)\le\E_{B_\Omega}(U),
\qquad
\|v\|_{L^q(\Omega)}\ge\|U\|_{L^q(B_\Omega)}.
\]
The extremal of the ball has the form $U=\varphi(u_{B_\Omega})$, so we ``desymmetrize'' it: we look for $v$ of the form $g(u_\Omega)$, slicing $\Omega$ by the torsion sublevel sets $\Omega_s=\{u_\Omega<s\}$. To each profile $g$ we associate the profile functional
\[
\I(g)=\int_{\min u_\Omega}^0 g'(s)^{N+1}|\Omega_s|\dd s,
\]
which coincides with the Monge--Amp\`ere energy $\E_\Omega(g(u_\Omega))$ whenever $g(u_\Omega)$ is convex.}

{The profile is chosen as follows. Each $\Omega_s$ is paired with the ball centered at the origin having the same torsional rigidity. If $S(s)$ is the corresponding ball level, the reverse Saint-Venant inequality \cite{BNT09} gives $0<S'\le1$. We transplant the slope of $\varphi$, setting $g'=\varphi'\circ S$ and $g(0)=0$. This preserves the profile functional, $\I(g)=\E_{B_\Omega}(U)$, while $S'\le1$ increases the absolute values, so that $\|g(u_\Omega)\|_{L^q(\Omega)}\ge\|U\|_{L^q(B_\Omega)}$. The function $g(u_\Omega)$ need not be convex, so $\I(g)$ is not, in general, its Monge--Amp\`ere energy. The remaining step is to construct a convex minorant $\tilde v\le g(u_\Omega)$ with $\E_\Omega(\tilde v)\le\I(g)$.
}

%The idea of the proof of Theorem \ref{thm:q} (and hence Theorem \ref{thm:KJ}) is, {in some sense}, dual to the Kohler-Jobin one.
%To fix the ideas, let be $1<q<\infty$ and $U$ an extremal for $\Lambda_q(B_\Omega)$.
%{To prove \eqref{eq:q}, it is enough to find $v\in\A(\Omega)$ such that
%\[
%\E_\Omega(v)\le\E_{B_\Omega}(U),
%\qquad
%\|v\|_{L^q(\Omega)}\ge\|U\|_{L^q(B_\Omega)}.
%\]
%}
%
%{We look for the test function to be of the form $v=g(u_\Omega)$}, so that the torsion sublevel sets $\Omega_s=\{u_\Omega<s\}$ are used as coordinates {cercherei un sinonimo, non mi piace coordinates}, and the function $g$ to be such that
%\[
% {\I(g)}=\E_{B_\Omega}(U),
%\qquad
%\|g(u_\Omega)\|_{L^q(\Omega)}\ge\|U\|_{L^q(B_\Omega)},
%\]
%{where $\I(g)$ is the profile functional defined below, which plays the role of the energy $\E_\Omega(g(u_\Omega))$.}
%
%This is motivated by the observation that the extremal $U$ of the ball has the form $U=\varphi(u_{B_\Omega})$, so the idea was to desymmetrize it. The resulting $g(u_\Omega)$ has $L^q$ norms bigger than the ones of $U$, but it is not necessarily convex. {Anyway}, we can define its profile functional
%\[
%\I(g)=\int_{\min u_\Omega}^0 g'(s)^{N+1}|\Omega_s|\dd s.
%\]
% We observe that, in the case in which $g(u_\Omega)$ is convex, its profile functional {coincides} with the Monge--Ampère energy. Moreover we prove that it holds $\I(g)=\E_{B_\Omega}(U)$.  The remaining step is to construct a convex minorant $\tilde v\le g(u_\Omega)$ with $\E_\Omega(\tilde v)\le\I(g)$.

\medskip

{The paper is organized as follows. In Section~\ref{sec:prelim} we recall some known facts from the literature. In Section~\ref{Sec3} we study the Monge--Amp\`ere Sobolev constant $\Lambda_q$ and its extremals on a ball, while in Section~\ref{sec:levelsets} we write the Monge--Amp\`ere energy $\E_\Omega$ of smooth and non-smooth convex functions in terms of their sublevel sets. The desymmetrization procedure is given in Section~\ref{sec:transplant} and the convexification in Section~\ref{sec:convex}. The main theorems are proved in Section~\ref{sec:conclusion}.}

\section{Preliminaries}\label{sec:prelim}
\subsection{Monge--Ampère measure}
For the content of this section we refer, {for example, to \cites{DePhilippisFigalli,Fi17,Gut01}}.
We first recall that given an open convex set $\Omega\subset\R^N$, the \emph{subdifferential} of a convex function $u:\Omega\rightarrow\R$ is given by
\begin{equation} \label{subdiff}
\partial u(x)=\{p\in\R^N:u(y)\ge u(x)+\langle p,y-x\rangle\quad \forall \,y\in\Omega\}.
\end{equation}
Then, one defines the \emph{Monge--Ampère measure} of $u$ as follows
\begin{equation*}
    M_u(G):=\abs{\partial u(G)}\quad\text{for every Borel set } G\subset\Omega,
\end{equation*}
where
\begin{equation*}
    \partial u(G):=\bigcup_{x\in G}\partial u(x).
\end{equation*}
It is possible to show that the restriction of $M_u$ to the Borel $\sigma$-algebra is actually a measure (see \cite{Gut01}*{Theorem 1.1.13}). We remark that, if $u\in C^2(\Omega)$, then the change of variable formula gives
\begin{equation*}
    \abs{\partial u(G)}=\abs{\nabla u(G)}=\int_G \det \nabla^2 u\dd x\quad \text{for every Borel set } G\subset\Omega,
\end{equation*}
and then
\begin{equation*}
    M_u=\det \nabla^2u\dd x \quad\text{in }\Omega.
\end{equation*}
Given an open convex set $\Omega\subset\R^N$ and a Borel measure $\nu$ on $\Omega$, a convex function $u:\Omega\rightarrow\R$ is called an \emph{Alexandrov solution} to the Monge--Ampère equation
\begin{equation*}
    \det \nabla^2u=\nu,
\end{equation*}
if $\nu=M_u$ as Borel measures.

{The Monge--Ampère measure behaves well under affine transformations. Let $\Phi(x)=Ax+b$ with $|\det A|=d$, let $u$ be convex in $\Omega$ and set $v=u\circ\Phi^{-1}$ in $\Phi\Omega$. Then $\partial v(\Phi(x))=A^{-T}\partial u(x)$, so that $M_v(\Phi G)=d^{-1}M_u(G)$ for every Borel set $G\subset\Omega$; in particular, if $M_u=f\dd x$, then $M_v=d^{-2}(f\circ\Phi^{-1})\dd y$. Consequently,}
\begin{equation}\label{eq:affinerule}
\E_{\Phi\Omega}(v)=d^{-1}\E_\Omega(u),
\quad
\int_{\Phi\Omega}|v|^q{\dd y}=d\int_\Omega|u|^q\dd x
\quad(q<\infty),
\end{equation}
while $\|v\|_{L^\infty(\Phi\Omega)}=\|u\|_{L^\infty(\Omega)}$.

{We now collect, without proof, some results from the literature that will be used later.} We start {with} the \emph{Alexandrov maximum principle}, {which estimates} a function $u\in\A(\Omega)$ at a point $x$ in terms of the distance from $x$ to the boundary and the Monge--Ampère measure of the domain (see
\cite{Gut01}*{Theorem 1.4.2}).
\begin{theorem}
    {There exists a constant $c(N)>0$, depending only on $N$, such that for every bounded open convex set $\Omega\subset\R^N$ and every $u\in\A(\Omega)$}
    \begin{equation}\label{AMP}
        \abs{u(x)}^N\leq c(N)(\mathrm{diam}(\Omega))^{N-1}\mathrm{dist}(x,\,\partial\Omega)M_u(\Omega)\quad \forall x\in\Omega.
    \end{equation}
\end{theorem}
{The next result combines \cite{Le18}*{Theorem 4.2 and Proposition 2.8}; in the smooth uniformly convex setting it is due to \cite{Ts90}.}
\begin{theorem}\label{fact:sublinear}
    Let $\Omega$ be a bounded open convex set in $\R^N$. Then, for each $1\leq q<\infty$, $q\ne N+1$, there exists a nonzero solution $w_q\in C^\infty(\Omega)\cap C(\overline{\Omega})$, {strictly convex in $\Omega$}, to the Dirichlet problem
    \begin{equation*}
        \begin{cases}
            \det \nabla^2 w_q=(-w_q)^{q-1} & \text{ in }\Omega\\
            w_q=0 & \text{ on }\partial\Omega.
        \end{cases}
    \end{equation*}
    Moreover, {if $1\le q<N+1$, then $w_q$ is unique and} minimizes the functional
    \begin{equation}\label{Funzionale J}
        J_q(v)=\frac{\E_\Omega(v)}{N+1}-\frac1{q}\int_\Omega(-v)^{q}\dd x
    \end{equation}
    over the space $\mathcal{A}(\Omega)$.
    When $q=1$, $w_1=u_\Omega$ and $\E_\Omega(u_\Omega)=T(\Omega)$.
\end{theorem}
The next result deals with the eigenvalue problem \eqref{eq:eigen}. It was first proved in \cite{Li85} {for smooth uniformly convex domains, the variational characterization being due to \cite{Ts90}}, and then extended in \cite{Le18}*{Theorem 1.1} {to every bounded open convex set}.
\begin{theorem}\label{fact:eigen}
    Let $\Omega$ be a bounded open convex set in $\R^N$. Then there exists a nonzero convex solution $\psi_1\in C^\infty(\Omega)\cap C^{0,\beta}(\overline{\Omega})$ for all $\beta\in(0,1)$ to the problem
    \begin{equation*}
        \begin{cases}
            \det \nabla^2\psi_1=\sigma_1(\Omega)(-\psi_1)^N & \text{ in } \Omega\\
            \psi_1=0 & \text{ on }\partial\Omega.
        \end{cases}
    \end{equation*}
    {If $\lambda>0$ and a nonzero convex $v\in C(\overline\Omega)$, with $v=0$ on $\partial\Omega$, solve $\det\nabla^2v=\lambda(-v)^N$ in $\Omega$, then $\lambda=\sigma_1(\Omega)$ and $v=m\psi_1$ for some $m>0$.} Moreover, $\sigma_1(\Omega)$ admits the following variational characterization
    \begin{equation*}
        \sigma_1(\Omega)=\min_{v\in\mathcal{A}(\Omega)}\frac{\E_\Omega(v)}{\displaystyle\int_\Omega(-v)^{N+1}\dd x},
    \end{equation*}
    where the minimum is attained by the eigenfunction $\psi_1$.
\end{theorem}
{The next result is the reverse Saint-Venant inequality for the Monge--Amp\`ere operator, proved in \cite{BNT09} for smooth sets (see also \cite{BNT11} for an alternative proof). %This is the only case we need, since it will be applied to the sublevel sets of $u_\Omega$ (see Section~\ref{sec:transplant}). 
The inequality extends to every bounded open convex set by approximation, since $T$ is continuous with respect to the Hausdorff convergence of the domains (this follows from \cite{Le18}*{Proposition 4.4} with $p=0$, {that is $q=1$ in our notation,} arguing as in the proof of \cite{Le18}*{Theorem 1.4(i)}; see also Corollary~\ref{cor:GS}).}
\begin{theorem}\label{fact:BNT}
    Let $\Omega$ be a bounded open strictly convex set in $\R^N$ with smooth boundary, and {let $\Omega^\sharp$ be the ball centered at the origin with $|\Omega^\sharp|=|\Omega|$}. Then
    \begin{equation*}
    \label{fact:BNTeq}
        T(\Omega)\geq T(\Omega^\sharp)=\frac{\abs{\Omega}^\frac{N+2}{N}}{(N+2)\omega_N^\frac{2}{N}},
    \end{equation*}
    with equality if and only if $\Omega$ is an ellipsoid.
\end{theorem}
{Theorem \ref{fact:BNT} gives that if $\Omega$ is not an ellipsoid and $B$ is any ball, then
    \begin{equation}\label{eq:SV}
        \frac{T(\Omega)}{|\Omega|^{\frac{N+2}{N}}}>\frac{T(B)}{|B|^{\frac{N+2}{N}}}.
    \end{equation}
    }
    
{For $u\in\A(\Omega)$, its Schwarz symmetrization $u^\sharp$ is the radial function on $\Omega^\sharp$, nondecreasing in $|x|$, such that $\{u^\sharp<t\}$ is a ball centered at the origin with $|\{u^\sharp<t\}|=|\{u<t\}|$ for every $t$. In general, the energy $\E_\Omega$ is not monotone under Schwarz symmetrization (see \cite{Tso89}*{Section 7}). When $\Omega$ is a ball, instead, it decreases, as stated in the next result, contained in \cite{BB12}*{Theorems 4.1 and 4.2}.}
\begin{theorem}\label{fact:BB}
If $u\in\A(B_R)$, then $u^\sharp\in\A(B_R)$ and
\begin{equation*}
\E_{B_R}(u^\sharp)\le\E_{B_R}(u),
\qquad
\|u^\sharp\|_{L^q(B_R)}=\|u\|_{L^q(B_R)}
\quad(1\le q\le\infty).
\end{equation*}
\end{theorem}

We conclude this section with the following lemma, which in particular will be used in the proof of Theorem \ref{thm:q} in the case $q\rightarrow+\infty$.
\begin{lemma}\label{lem:infty}
For every bounded open convex set $\Omega$, it holds
\begin{equation}\label{eq:qlimit}
\lim_{q\to\infty}\Lambda_q(\Omega)=\Lambda_\infty(\Omega).
\end{equation}
Moreover on the ball $B_R$ we have
\begin{equation}\label{eq:ballinfty}
\Lambda_\infty(B_R)=\frac{\omega_N}{R^N},
\end{equation}
with minimum attained by $U_\infty(x)=|x|-R$.
\end{lemma}
\begin{proof}
The inequality $\|v\|_{L^q}\le|\Omega|^{1/q}\|v\|_\infty$ gives
\[
\Lambda_q(\Omega)\ge|\Omega|^{-(N+1)/q}\Lambda_\infty(\Omega).
\]
Conversely, for each fixed admissible $v$ of finite energy, we have
\begin{equation*}
    \limsup_{q\to\infty}\Lambda_q(\Omega)\le R_\infty(v),
\end{equation*} 
since $\|v\|_{L^q}\to\|v\|_\infty$. {Taking the infimum over $v$, and recalling that $|\Omega|^{-(N+1)/q}\to1$,} \eqref{eq:qlimit} is proved. Now we prove \eqref{eq:ballinfty}. From Theorem \ref{fact:BB}, it is sufficient to minimize $R_{\infty}(v)$ on radial convex functions $V(x)=z(|x|)$. Then, using $\|V\|_{L^{\infty}(B_R)}=-V(0)$ and $V(R)=0$, applying Jensen's inequality we have
\begin{multline*}
    \|V\|_{L^\infty(B_R)}^{N+1}=\left(\int_0^R z'(r)\dd r\right)^{N+1}\le \\ \le R^N\int_0^R z'(r)^{N+1}\dd r=\frac{R^N}{\omega_N}\E_{B_R}(V),
\end{multline*}
where in the last equality we have used \eqref{eq:radialenergy}.
The cone function has constant radial derivative and gives equality. Moreover its Monge--Ampère measure is $\omega_N\delta_0$, where $\delta_0$ is the Dirac delta concentrated at the origin, so its energy is $\omega_N R$.
\end{proof} 
 
\subsection{The support function of a convex set}\label{Support functions}
 
\begin{figure}[tbp]
\centering
\begin{tikzpicture}[scale=1.15]
% convex body K (ellipse) and origin
\fill[blue!6] (0,0) ellipse [x radius=2.2, y radius=1.3];
\draw[thick] (0,0) ellipse [x radius=2.2, y radius=1.3];
\node at (-0.9,-0.35) {$K$};
\fill (0,0) circle (1.3pt) node[below left] {$0$};
% supporting hyperplane {<x,xi> = h_K(xi)}, xi at 35 degrees
\draw[thick,blue!60!black] (0.943,2.054) -- (2.779,-0.568)
  node[below right,font=\small] {$\{\langle x,\xi\rangle=h_K(\xi)\}$};
% distance from the origin
\draw[dashed] (0,0) -- (1.597,1.119);
\draw (1.494,1.266) -- (1.347,1.163) -- (1.450,1.016);
\node[above left,font=\small] at (0.85,0.6) {$h_K(\xi)$};
% support point and outer normal
\fill[red!70!black] (2.033,0.497) circle (1.8pt) node[below left] {$y$};
\draw[-latex,thick,red!70!black] (2.033,0.497) -- (2.770,1.013) node[right] {$\xi$};
\end{tikzpicture}
\caption{{The support point $y$ of $K$ in the direction $\xi$: the hyperplane $\{\langle x,\xi\rangle=h_K(\xi)\}$ supports $K$ at $y$, at distance $h_K(\xi)$ from the origin.}}
\label{fig:support}
\end{figure}
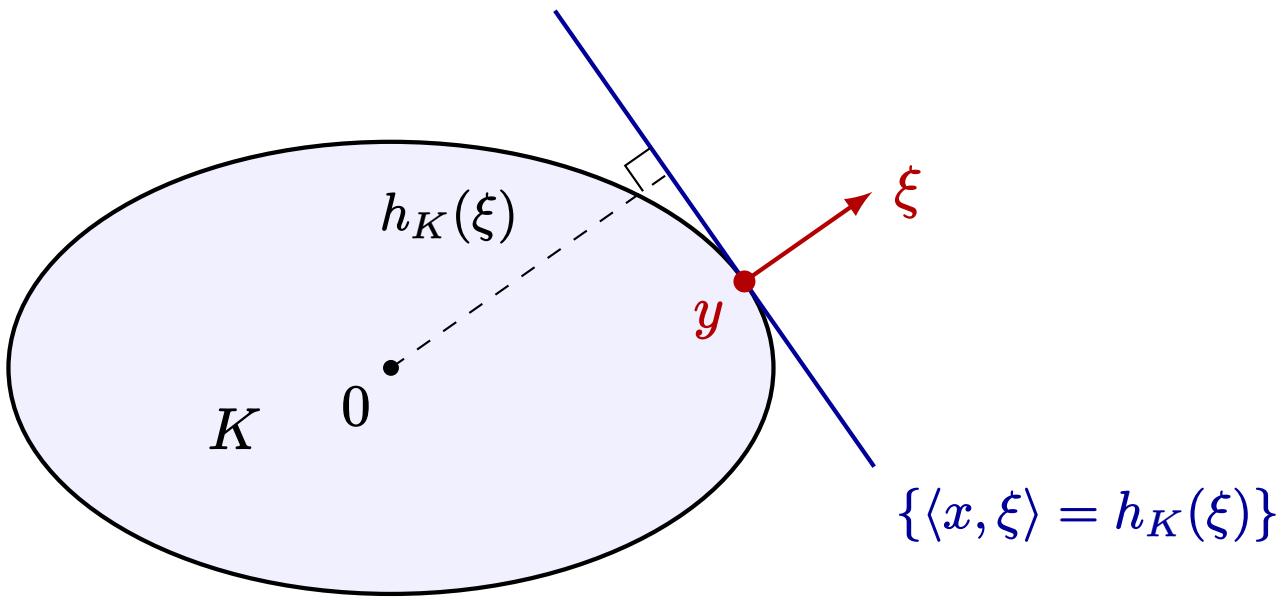

{We refer the reader to \cite{Sch14} for the content of this subsection.} Since a closed convex set is the intersection of its supporting halfspaces, such a set
can conveniently be described by specifying the position of its support planes, given
their outer normal vectors. This description is provided by the support function. Let $K\subset\R^N$ be a closed convex set with $\emptyset\not=K\not=\R^N$. The \emph{support function} $h(K,\,\cdot\,)=h_K(\,\cdot\,)$ is defined by
\begin{equation*}
    h_K(\xi)=\sup\{\langle x,\xi \rangle\,:\, x\in K \} \quad\text{for }\xi\in\R^N.
\end{equation*}
We have that
\begin{equation*}
    x\in K\iff \langle x,\xi\rangle\leq h_K(\xi) \quad \text{for all } \xi\in\R^N.
\end{equation*}
{By the definition and the previous characterization,} $h_K\leq h_L$ if and only if $K\subset L$. Moreover we recall that $h_{\lambda K}(\,\cdot\,)=\lambda {h_K}(\,\cdot\,)$ for $\lambda\geq0$ and $h(-K,\xi)=h(K,-\xi)$. We observe that if $K$ is also bounded, namely $K$ is a \emph{convex body}, then the supremum in the definition of {$h_K(\xi)$} is attained and finite for each $\xi$, and $h_K(\,\cdot\,)$ is a sublinear function. {A point $y\in K$ with $\langle y,\xi\rangle=h_K(\xi)$ is called a \emph{support point} of $K$ in the direction $\xi$ (see Figure \ref{fig:support}); the set of such points is $K\cap\{x:\langle x,\xi\rangle=h_K(\xi)\}$, and it reduces to a single point for every $\xi$ when $K$ is strictly convex.}

The next result, given in \cite{Sch14}*{Theorem 1.7.1}, shows that there is a bijection between {sublinear functions on $\R^N$} and convex bodies.
\begin{theorem}\label{S1}
    If $f:\R^N\rightarrow\R$ is a sublinear function, then there is a unique convex body $K\subset\R^N$ with support function $f$.
\end{theorem}
We also recall the following formula that shows the behaviour of the support function under Minkowski combination of convex bodies. {More precisely}, if $K$ and $L$ are convex bodies and $\lambda_1,\,\lambda_2\geq0$, then
\begin{equation}\label{eq:linear_support}
    h_{\lambda_1 K+\lambda_2 L}=\lambda_1{h_K}+\lambda_2 h_L.
\end{equation}
{We recall that $d_H(K,L)=\max_{\Sph}|h_K-h_L|$, so that} Hausdorff convergence of convex bodies is equivalent to uniform convergence of their support functions on $\Sph$. {Moreover, if $K$ and $L$ are convex bodies and $h_K\le h_L-\delta$ on $\Sph$ for some $\delta>0$, then $K+\delta\overline{B_1}\subseteq L$; in particular, if $L=\overline\Omega$, then $K\subset\Omega$.} Furthermore, {a decreasing sequence $\{K_j\}_{j\in\mathbb{N}}$ of convex bodies converges in the Hausdorff metric to their intersection, while an increasing sequence with bounded union converges to the closure of the union.}

Another particularly useful representing function is the following. Let $K$ be a compact and {star-shaped} set (we assume for simplicity that it is {star-shaped} with respect to the origin). We define its \emph{radial function} as
\begin{equation*}
    \rho_K(x):=\rho(K,x)=\max\{\lambda\geq0:\lambda x\in K\}\quad \text{for }x\in\R^N\setminus\{0\}.
\end{equation*}
It satisfies $\rho_{\alpha K}(x)=\alpha\rho_K(x)$ and $\rho_K(\alpha x)=\alpha^{-1}\rho_K(x)$ for $\alpha>0$, and{, by integration in polar coordinates,}
\begin{equation}\label{eq:polar}
    \abs{K}=\frac{1}{N}\int_{\Sph}\rho_K(\xi)^N\dd\Hn(\xi).
\end{equation}
 
\section{The Monge--Ampère Sobolev constant}\label{Sec3}
 
Let us collect some known and new facts on the Sobolev constant $\Lambda_q(\Omega)$ defined in \eqref{eq:quotient}. We have already observed that for $q=N+1$,  $\Lambda_q(\Omega)$  is the Monge--Ampère eigenvalue, while for $q=1$ we have $\Lambda_1(\Omega)=T(\Omega)^{-N}$. {In the next proposition we show that the infimum in \eqref{eq:quotient} is attained for every $1\le q\le\infty$, and we identify the minimizers for $1\le q\le N+1$ by means of Theorems \ref{fact:sublinear} and \ref{fact:eigen}.}
 
\begin{proposition}\label{prop:var}
Let $\Omega$ be a bounded open convex set in $\R^N$. Then for every $1\leq q\leq +\infty$ we have $0<\Lambda_q<+\infty$ and the infimum in \eqref{eq:quotient} is attained. For $1\leq q <N+1$ it is attained at $w_{q}$ given in Theorem \ref{fact:sublinear}. In the case $q=1$, $\Lambda_1=T^{-N}$ and the infimum is attained by $u_\Omega$; when $q=N+1$ we have $\Lambda_{N+1}=\sigma_1$ and the infimum is attained at $\psi_1$. Moreover, for every $1\leq q\leq+\infty$ and every invertible affine transformation $\Phi(x)=Ax+b$, with $d=\abs{\det A}$, we have
\begin{equation}\label{eq:affineLambda}
    \Lambda_q(\Phi(\Omega))=d^{-1-\frac{N+1}{q}}\Lambda_q(\Omega){;}
\end{equation}
{in particular,
\begin{equation}\label{eq:affineT}
    T(\Phi(\Omega))=d^\frac{N+2}{N}T(\Omega),\qquad\sigma_1(\Phi(\Omega))=d^{-2}\sigma_1(\Omega).
\end{equation}}
Hence $\Lambda_qT^{\beta_q}$ is affine invariant.
\end{proposition}
\begin{proof}
    We {denote by} $c(N)$ a dimensional constant that could change throughout the proof. To prove the existence of a minimizer we first show the compactness. Let $u\in\A(\Omega)$ be such that $\E_\Omega(u)<+\infty$. Let $x_0\in\Omega$ be fixed and consider the set
    \begin{equation*}
        D=\left\{x\in\Omega\,:\, u(x)<\frac{u(x_0)}{2} \right\}.
    \end{equation*}
    Then the function $u(x)-u(x_0)/2$ belongs to $\A(D)$ and, applying \eqref{AMP} on this set, we have
    \begin{multline}\label{AMP su D}
        \abs{u(x)-\frac{u(x_0)}{2}}^N\leq c(N)(\mathrm{diam}(D))^{N-1}\mathrm{dist}(x,\,\partial D)M_u(D), \\ \text{for all }x\in D.
    \end{multline}
    Using $-u(x)>-u(x_0)/2$ for $x\in D$, we have
    \begin{equation*}
        \E_\Omega(u)=\int_\Omega (-u)\dd M_u\geq\int_D (-u)\dd M_u \ge -\frac{u(x_0)}{2}M_u(D),
    \end{equation*}
    and then
    \begin{equation}\label{Stima M_u(D)}
        M_u(D) \le  \frac{2}{-u(x_0)}\E_\Omega(u).
    \end{equation}
    Thus, from \eqref{AMP su D}-\eqref{Stima M_u(D)}, using $\mathrm{diam}(D)\leq\mathrm{diam}(\Omega)$ and $\mathrm{dist}(x,\,\partial D)\leq\mathrm{dist}(x,\,\partial \Omega)$, and choosing $x=x_0$, we get
%    \begin{equation*}
%        \abs{u(x_0)}^{N+1}\leq c(N)(\mathrm{diam}(\Omega))^{N-1}\mathrm{dist}(x_0,\,\partial \Omega)\E_\Omega(u).
%    \end{equation*}
%    Since $x_0\in\Omega$ is arbitrary, we have
    \begin{equation}\label{AMP2}
        \abs{u(x)}^{N+1}\leq c(N)(\mathrm{diam}(\Omega))^{N-1}\mathrm{dist}(x,\,\partial \Omega)\,\E_\Omega(u),\quad \forall x\in\Omega.
    \end{equation}
    We have that $\Lambda_q>0$ combining $\|u\|_{L^q(\Omega)}\leq\abs{\Omega}^\frac{1}{q}\|u\|_{L^\infty(\Omega)}$ and \eqref{AMP2}. Moreover, using the torsion function $u_\Omega$ as test function in \eqref{eq:quotient}, we have
    \begin{equation*}
        \Lambda_q(\Omega)\leq\frac{\E_\Omega(u_\Omega)}{\|u_\Omega\|_{L^q(\Omega)}^{N+1}}=\frac{\|u_\Omega\|_{L^1(\Omega)}}{\|u_\Omega\|_{L^q(\Omega)}^{N+1}}<+\infty.
    \end{equation*}
    {Let now $\{u_k\}_{k\in\mathbb{N}}\subset\A(\Omega)$ be a minimizing sequence, normalized by $\|u_k\|_{L^q(\Omega)}=1$. Then $\sup_{k}\E_\Omega(u_k)\leq M_1<+\infty$ and, by \eqref{AMP2},
    \begin{equation*}
        \sup_k\|u_k\|_{L^\infty(\Omega)}\leq M_2,\qquad |u_k(x)|\le M_2\,\mathrm{dist}(x,\partial\Omega)^{\frac1{N+1}}\quad\forall x\in\Omega,
    \end{equation*}
    where $M_2=M_2(N,\Omega,M_1)$.}
    Since the functions $u_k$ are convex and equibounded, they are equicontinuous on every compact subset of $\Omega$. {Together with the uniform decay at $\partial\Omega$ given by the previous estimate, this gives equicontinuity on $\overline\Omega$. Then from the \emph{Arzelà-Ascoli Theorem}, up to a subsequence, $u_k\rightarrow u$ uniformly on $\overline\Omega$; in particular $u$ is convex, $u=0$ on $\partial\Omega$ and $\|u\|_{L^q(\Omega)}=1$ (also for $q=\infty$), so that $u\in\A(\Omega)$.} {By \cite{Gut01}*{Lemma 1.2.3}, $M_{u_k}\rightharpoonup M_u$ weakly in $\Omega$. Fix an open set $\Omega'\Subset\Omega$; since $-u_k\ge\delta>0$ on $\Omega'$ for $k$ large, $M_{u_k}(\Omega')\le\E_\Omega(u_k)/\delta$ is bounded, and the uniform convergence $u_k\to u$ gives
    \[
    \int_{\Omega'}(-u)\dd M_u\le\liminf_{k}\int_{\Omega'}(-u_k)\dd M_{u_k}\le\liminf_{k}\E_\Omega(u_k)=\Lambda_q(\Omega).
    \]
    Letting $\Omega'\uparrow\Omega$ we get $\E_\Omega(u)\le\Lambda_q(\Omega)$, so $u$ is a minimizer.}

    Consider now $q<N+1$ and fix $v\in\A(\Omega)$ with $\E_\Omega(v)<+\infty$. From \eqref{Funzionale J} we have
    \begin{equation*}
        J_{q}(cv)=c^{N+1}\frac{\E_\Omega(v)}{N+1}-\frac{c^q}{q}\int_\Omega(-v)^q\dd x,\quad c>0.
    \end{equation*}
    Then the minimization of the previous functional in $c>0$ gives
    \begin{equation*}
        c_{\min}=\left(\dfrac{\int_\Omega (-v)^q\dd x}{\E_\Omega(v)} \right)^\frac{1}{N-q+1},
    \end{equation*}
    and then{, with $R_q$ as in \eqref{eq:quotient},}
    \begin{equation*}
        \min_{c>0}J_{q}(cv)=J_{q}(c_{\min}v)=-\frac{N+1-q}{q(N+1)}R_q(v)^{-\frac{q}{N-q+1}}.
    \end{equation*}
    From {Theorem \ref{fact:sublinear}} we have that $w_{q}$ minimizes $J_{q}$, then it minimizes $R_q$. The case $q=N+1$ is precisely Theorem \ref{fact:eigen}. Finally \eqref{eq:affineLambda} {follows from \eqref{eq:affinerule}, since $u\mapsto u\circ\Phi^{-1}$ is a bijection between $\A(\Omega)$ and $\A(\Phi(\Omega))$. Applying it with $q=1$ and $q=N+1$ we get \eqref{eq:affineT}, and the affine invariance of $\Lambda_qT^{\beta_q}$ follows from $-1-\frac{N+1}{q}+\beta_q\frac{N+2}{N}=0$.}
\end{proof}

\begin{remark}%\label{rem:superlinear}
For $N+1<q<\infty$, the functional $J_{q}$ is unbounded from below: for any fixed $v\in\A(\Omega)$ of finite energy,
\[
J_{q}(cv)=\frac{c^{N+1}}{N+1}\E_\Omega(v)
-\frac{c^q}{q}\int_\Omega{(-v)^q}\dd x\longrightarrow-\infty.
\]
The homogeneous quotient defining $\Lambda_q$ still has a positive attained minimum, as just proved. In what follows, we only need a radial minimizer on the ball { of the form $\varphi(u_B)$}; Lemma~\ref{lem:ball} constructs one for every finite $q>1$, without using uniqueness of the superlinear equation.
\end{remark}

In the range $1\le q\le N+1$, the constants $\Lambda_q$ were already studied by Ghilli and Salani \cite{GS}, {who} also proved an isoperimetric result as in \cite{BNT09} for every $q\in[1,N+1]$,
\begin{equation}\label{GhilliSalani}
    \Lambda_q(\Omega)\le\Lambda_q(\mathcal{E}(\Omega){)},
\end{equation}
with equality if and only if $\Omega$ is an ellipsoid. We observe that {\eqref{GhilliSalani} extends to every $q>N+1$, as a consequence of Theorem \ref{thm:q} (see Corollary \ref{cor:GS} below).}

\subsection{The extremal of the ball}
{Since ellipsoids are affine images of balls, we now study the extremals of $\Lambda_q$ on a ball $B=B_R=\{x:|x|<R\}$.}

{First, if }$V(x)=v(|x|)$ is a radial convex function in $\A(B_R)$, then $v(r)$ is {a nondecreasing} and convex function.
By the definition \eqref{subdiff} in $x\in \partial B_r$, one can prove
\[
\partial V(x)=\Big\{s \frac{x}{r}:\ s\in[v'_-(r),v'_+(r)]\Big\}.
\]
{At} $x=0$, $v'_+(0)\ge0$, and it can possibly be strictly positive, hence $M_V(\{0\})=\omega_N v'_+(0)^N$. 
{By monotonicity of $v'$, $\partial V(B_r)$ is a ball of radius $v'_-(r)$, hence $M_V(B_r)=\omega_N v'_-(r)^N=\omega_N v'(r)^N$ for almost every $r$. By the Cavalieri principle $\E_{B_R}(V)=\int_{v(0)}^0M_V(\{V<t\})\dd t$ and the change of variable $t=v(r)$, we get}
\begin{equation}\label{eq:radialenergy}
\E_{B_R}(V)=\omega_N\int_0^R v'(r)^{N+1}\dd r.
\end{equation}

Now recall that the torsion function in $B_{R}$ is
\begin{equation*}
{u_B(x)=u_{B_R}(x)}=\frac{|x|^2-R^2}{2},
\end{equation*}
its minimum is $m_B=-R^2/2$, and we {set}
\begin{equation*}\label{eq:muB}
\mu_B(\vartheta)=|\{u_B<\vartheta\}|
=\omega_N(R^2+2\vartheta)^{N/2},\qquad m_B\le\vartheta\le0.
\end{equation*}
The following Lemma \ref{lem:ball} shows that for each {$q\in (1,+\infty)$} there is a radial function achieving the infimum in the definition of {$\Lambda_q(B_R)$}{, and that it is a function of $u_B$.}

\begin{lemma}\label{lem:ball}
For every $1<q<\infty$, there exists a radial extremal $U\in\A(B_R)$ such that
\[
 \frac{\E_{B_R}(U)}{\|U\|_{L^q(B_R)}^{N+1}}=\Lambda_q(B_R),\qquad U=\varphi(u_B),
\]
where $\varphi\in C^1([m_B,0])$, $\varphi(0)=0$, and $\varphi'>0$ on $[m_B,0]$. If we normalize $\|U\|_{L^q(B_R)}=1$, then it solves{, in the Alexandrov sense,}
\begin{equation}\label{eq:ballEL}
\det \nabla^2U=\Lambda_q(B_R)(-U)^{q-1}\quad\text{in }B_R.
\end{equation}
Furthermore,%{with $\mu_B$ as in \eqref{eq:muB},}
\begin{equation}\label{eq:ballenergy}
\E_B(U)=\int_{m_B}^0\varphi'(\vartheta)^{N+1}\mu_B(\vartheta)\dd\vartheta.
\end{equation}
\end{lemma}
 
\begin{proof}
By Theorem~\ref{fact:BB}, the infimum defining $\Lambda_q(B_R)$ can be restricted to radial convex functions. We construct the minimizer through the larger one-dimensional problem
\begin{equation}\label{eq:onedmin}
\lambda_q^{\rm rad}:=
\inf_{\substack{v\in W^{1,N+1}(0,R)\setminus\{0\}\\v(R)=0}}
\frac{\displaystyle\omega_N\int_0^R|v'|^{N+1}\dd r}
{\displaystyle\left(N\omega_N\int_0^R|v|^q r^{N-1}\dd r\right)^{(N+1)/q}},
\end{equation}
where no monotonicity or convexity constraint is imposed. Let us normalize the weighted $L^q$ integral in the denominator to be  $1$. The condition $v(R)=0$ implies that bounding $\|v'\|_{L^{N+1}}$ is equivalent to {bounding} the Sobolev norm, so any minimizing sequence is bounded in $W^{1,\,N+1}$. Compactness in $C([0,R])$ and weak lower semicontinuity give a minimizer {$w$} for every finite $q$, and {replacing $w$ by $-|w|$} we may assume that {$w\le0$}.

{Since no condition is imposed at $r=0$, the Euler--Lagrange equation gives}
\[
{|w'(r)|^{N-1}w'(r)
=N\lambda_q^{\rm rad}\int_0^r t^{N-1}\big(-w(t)\big)^{q-1}\dd t.}
\]
In particular {$w'(0)=0$ and $w$ is nondecreasing. Since it is nonzero, $w(0)<0$; the integral is positive for $r>0$, so $w'>0$ there. Then $w(R)=0$ implies $w<0$ on $[0,R)$. The same identity shows that $w'$ is nondecreasing, hence $w$ is convex.}

Consequently {$U(x)=w(|x|)$} belongs to $\A(B_R)$ and, by \eqref{eq:radialenergy}, its quotient is equal to $\lambda_q^{\rm rad}$, hence
\[
\Lambda_q(B_R)\le \frac{\E_B(U)}{\norm{U}_{L^q(B_R)}^{N+1}}=\lambda_q^{\rm rad},
\]
thus $\lambda_q^{\rm rad}=\Lambda_q(B_R)$ as every radial admissible function gives a competitor in \eqref{eq:onedmin}. {Since $w'>0$ in $(0,R]$, the Euler--Lagrange identity reads}
\begin{equation}\label{eq:radial}
{w'(r)^N=N \Lambda_q(B_R)\int_0^r t^{N-1}\big(-w(t)\big)^{q-1}\dd t,}
\end{equation}
which shows that $U$ {solves \eqref{eq:ballEL} classically in $B_R\setminus\{0\}$; since $w'(0)=0$, we have $M_U(\{0\})=0$, so $U$ is an Alexandrov solution in $B_R$.}
On the other hand, \eqref{eq:radial} also shows that
\[
{\lim_{r\to R} w'(r)\in (0, +\infty), \quad
\lim_{r\to0}\frac{w'(r)}r
=\big(\Lambda_q(B_R)\,(-w(0))^{q-1}\big)^{1/N}>0.}
\]
To prove \eqref{eq:ballenergy}, {we write $U$ as a function of the torsion function: since $|x|=\sqrt{R^2+2u_B(x)}$, we have $U=\varphi(u_B)$ with}
\[
{\varphi(\vartheta)= w\big(\sqrt{R^2+2\vartheta}\big),
\qquad
\varphi'(\vartheta)=\frac{w'(r)}r,
\quad r=\sqrt{R^2+2\vartheta}.}
\]
%{By the two limits above, $\varphi$ extends to a function in $C^1([m_B,0])$ with $\varphi'>0$ at both endpoints.}
Then substituting $\vartheta=u_{B}(x)=(|x|^2-R^2)/2$ in \eqref{eq:radialenergy} we have \eqref{eq:ballenergy}.
\end{proof}

\section{The Monge--Ampère energy}\label{sec:levelsets}
{In this section we express the Monge--Ampère measure of the sublevel sets of a convex function, and hence its energy, through the support functions of the sublevel sets.} For $u\in\A(\Omega)$, set $t_0=\min u$ and consider the closed sublevel sets of $u$ and their support functions:
\[
L_t=\{x\in\overline\Omega:u(x)\le t\},
\qquad h_u(\xi,t)=h_{L_t}(\xi),\qquad t_0\le t\le0.
\]
We start by proving the following {formula} for the Monge--Ampère measure of the sublevel sets of a convex function $u$, without any smoothness assumption.
\begin{lemma}\label{lem:levels}
The function $h_u$ is continuous on $\Sph\times[t_0,0]$, nondecreasing and concave in $t$. For {$t_0<t<0$ we have $D^-_th_u(\xi,t)>0$ and}
\begin{equation}\label{eq:MAbound}
M_u(\{u<t\}){=}\frac1N\int_{\Sph}
\big(D^-_t h_u(\xi,t)\big)^{-N}\dd\Hn(\xi),
\end{equation}
where $D^-$ denotes the left derivative. Consequently,
\begin{equation}\label{eq:Ebound}
\begin{aligned}
\E_\Omega(u)
&=\int_{t_0}^0 M_u(\{u<t\})\dd t \\
&{=}\frac1N\int_{\Sph}\int_{t_0}^0
\big(D^-_t h_u(\xi,t)\big)^{-N}\dd t\dd\Hn(\xi).
\end{aligned}
\end{equation}
\end{lemma}
 
\begin{proof}
The convexity of the function $u$ gives
$\theta L_r+(1-\theta)L_t\subseteq L_{\theta r+(1-\theta)t}${, which, by \eqref{eq:linear_support} and the monotonicity of support functions with respect to inclusion, implies the concavity of $h_u$ in $t$.} Monotonicity follows from the inclusion $L_r\subseteq L_t$ for $r\le t$.
As a consequence of the convexity of $u$, one can prove that the sets $L_t$ are Hausdorff-continuous in $t${: continuity from above follows since $L_t=\bigcap_{r>t}L_r$, while continuity from below follows by approximating a point of $\{u=t\}$ along the segment joining it to a minimum point of $u$, on which $u<t$ (by convexity)}.
{Since $d_H(L_r,L_t)=\max_{\Sph}|h_u(\cdot,r)-h_u(\cdot,t)|$ (see Section \ref{Support functions}), $h_u(\xi,t)$ is continuous in $t$, uniformly in $\xi$; moreover, each $h_u(\cdot,t)$ is Lipschitz on $\Sph$ with constant $\max_{\overline\Omega}|x|$, which gives the continuity on $\Sph\times[t_0,0]$.}

{Note that $D^-_th_u(\xi,t)>0$ for $t<0$: otherwise, by concavity and monotonicity, $h_u(\xi,\cdot)$ would be constant on $[t,0]$, so that $L_t$ would touch $\partial\Omega$, which is impossible since $u=0$ on $\partial\Omega$.}
To prove \eqref{eq:MAbound}, let us fix $x$ with $r=u(x)<t$, $p\in\partial u(x)\setminus\{0\}$, and $\xi=p/|p|$. The definition of subdifferential gives 
\begin{equation*}
    \langle y,\xi\rangle\le\langle x,\xi\rangle+\frac{t-r}{\abs{p}}, \qquad \text{for $y\in L_t$}{\subset\Omega}.
\end{equation*}
Since $x\in L_r$, concavity yields
\begin{equation*}
D^-_t h_u(\xi,t)
\le\frac{h_u(\xi,t)-h_u(\xi,r)}{t-r}
\le\frac1{|p|}.
\end{equation*}
{Thus, setting $\rho_t(\xi)=\big(D^-_t h_u(\xi,t)\big)^{-1}$, which is Borel measurable in $\xi$, being a limit of difference quotients, $\partial u(\{u<t\})$ is contained in the star-shaped set
\[
K_t=\{p\in\R^N\setminus\{0\}:\abs{p}\le\rho_t(p/|p|)\}\cup\{0\}.
\]
Conversely, $\partial u(\{u<t\})$ contains $K_t'=\{p\in\R^N\setminus\{0\}:\abs{p}<\rho_t(p/|p|)\}\cup\{0\}$. Indeed, $0\in\partial u(\bar x)$ for every minimum point $\bar x$ of $u$, and $u(\bar x)=t_0<t$. Fix $\xi\in\Sph$ and $0<\lambda<\rho_t(\xi)$, and set
\[
F(x)=u(x)-\lambda\langle\xi,x\rangle,\qquad \Theta(r)=r-\lambda h_u(\xi,r),\quad t_0\le r\le t.
\]
The function $\Theta$ is convex and $\Theta'_-(t)=1-\lambda D^-_th_u(\xi,t)>0$, so that $\Theta(r)<\Theta(t)$ for some $r<t$. Choosing {a support point $x_r$ of $L_r$ in the direction $\xi$}, we get $F(x_r)\le\Theta(r)<\Theta(t)$, while $F(x)\ge t-\lambda h_u(\xi,t)=\Theta(t)$ whenever $u(x)=t$. Hence the minimum of $F$ on the compact set $L_t$ is attained at a point $x^*$ with $u(x^*)<t$. Since $\{u<t\}$ is open, $x^*$ is a local, hence global, minimum point in $\Omega$ of the convex function $F$, that is $\lambda\xi\in\partial u(x^*)$, with $x^*\in\{u<t\}$.}

{Since $K_t\setminus K_t'$ has measure zero, integrating in polar coordinates as in \eqref{eq:polar} we get \eqref{eq:MAbound}.}
Finally, integrating
$-u(x)=\int_{t_0}^0\chi_{\{u(x)<t\}}\dd t$
against $M_u$ and applying Cavalieri's principle we get \eqref{eq:Ebound}{; note that $D^-_th_u$ is a Borel function of $(\xi,t)$, so that the order of integration can be exchanged}.
\end{proof} 
When the function $u$ is strictly convex and of class $C^1$, {the left derivative in \eqref{eq:MAbound} can be computed explicitly}.
\begin{lemma}\label{lem:exact}
Assume $u\in\A(\Omega)\cap C^1(\Omega)$ is strictly convex. For $t_0<t<0$, let $y_t(\xi)$ be the unique support point of $L_t$ in direction $\xi\in\Sph$, and set
\[
\nabla u(y_t(\xi))=\gamma_t(\xi)\xi,
\qquad \gamma_t(\xi)>0.
\]
Then $\gamma$ is continuous, nondecreasing in $t$, and
\begin{equation}\label{eq:MAexact}
\begin{aligned}
&\partial_t h_u(\xi,t)=\frac1{\gamma_t(\xi)},
\\
&M_u(\{u<t\})=\frac1N\int_{\Sph}\gamma_t(\xi)^N\dd\Hn(\xi).
\end{aligned}
\end{equation}
\end{lemma}
 \begin{remark} 
{For $u$ of class $C^2$, \eqref{eq:MAexact} is equivalent, via the Gauss map of the level sets, 
to the classical identity 
\[
\int_{\{u<t\}}\det\nabla^2u\dd x=\frac1N\int_{\{u=t\}}K\,|\nabla u|^N\dd\Hn,
\]
 $K$ being the Gauss curvature of $\{u=t\}$ (see \cites{Reilly73,Tru97,Tso89}). Lemma \ref{lem:exact} recovers it under $C^1$ regularity and strict convexity, while Lemma \ref{lem:levels} extends it to every convex function, with $1/\gamma_t$ replaced by the left derivative $D^-_th_u$.}
\end{remark}
\begin{proof}[Proof of Lemma \ref{lem:exact}]
The strict convexity of $u$ ensures the existence of a unique minimum point $x_0$, and $\nabla u(x)\ne0$ for every $x\not=x_0$. Hence every interior level is a $C^1$ strictly convex hypersurface. It follows that for every $\xi\in\Sph$ there exists a unique support point $y_t(\xi)$ in the direction $\xi$ (equivalently $y_t$ is the inverse Gauss map). For the same reason, the function $\gamma_t(\xi)=\abs{\nabla u(y_t(\xi))}$ is well defined. Now we want to show that the map $t\mapsto \gamma_t$ is continuous.

If $(\xi_j,t_j)\to(\xi,t)$, then for $j$ large enough,  we have $y_{t_j}(\xi_j)\in L_{t/2}\subset\Omega$. Every limit $y$ satisfies $u(y)=t$ and $\nabla u(y)/|\nabla u(y)|=\xi$, by continuity of $u$ and $\nabla u$. From the uniqueness of the support point {we get} $y=y_t(\xi)${, hence} the whole sequence converges to $y_t(\xi)$. Then we get the continuity. Also $L_t\to\{x_0\}$ as $t\to t_0$, so $\gamma_t\to0$ uniformly.
 
Applying the definition of subdifferential at $y_{t_1}(\xi)$ and $y_{t_2}(\xi)$, where $t_1<t_2$, gives
\begin{equation*}%\label{eq:sandwich}
\frac1{\gamma_{t_2}(\xi)}
\le\frac{h_u(\xi,t_2)-h_u(\xi,t_1)}{t_2-t_1}
\le\frac1{\gamma_{t_1}(\xi)}.
\end{equation*}
Hence $\gamma_t$ is nondecreasing, and continuity gives
the first identity in \eqref{eq:MAexact}. {The second identity then follows from \eqref{eq:MAbound}.}
\end{proof}

Let us now apply Lemma \ref{lem:exact} to the Monge--Amp\`ere torsion function $u_\Omega$.
Let $x_0$ be the minimum point of $u_\Omega$ and $m=u_\Omega(x_0)$, so that $m=t_0$ for $u=u_\Omega$. For $m\le s\le0$, set
\begin{equation*}
\Omega_s=\{u_\Omega<s\},\qquad
\mu(s)=|\Omega_s|,\qquad
H(\xi,s)=h_{\{u_\Omega\le s\}}(\xi),
\end{equation*}
so that $H=h_{u_\Omega}$ with the notation of Lemma \ref{lem:levels}.
\begin{proposition}\label{prop:c1}
For $m<s<0$, $\Omega_s\subset\Omega$ is smooth and uniformly convex, and its torsion function is $u_\Omega-s$. Moreover,
\begin{equation}\label{eq:tau}
T(\Omega_s)=\tau(s):=\int_m^s\mu(r)\dd r,
\qquad \tau'(s)=\mu(s).
\end{equation}
The function $\mu$ is continuous and strictly increasing on $[m,0]$, with
$\mu(m)=0$ and $\mu(0)=|\Omega|$. Let $\gamma_s$ be as in Lemma \ref{lem:exact} with $u=u_\Omega$, then
\begin{equation}\label{eq:torsionspeed}
\partial_sH(\xi,s)=\frac1{\gamma_s(\xi)},
\qquad
\mu(s)=\frac1N\int_{\Sph}\gamma_s(\xi)^N\dd\Hn(\xi).
\end{equation}
\end{proposition}
\begin{proof}
{By Theorem \ref{fact:sublinear} with $q=1$ (see also \cites{Caf90a,CY77}), $u_\Omega$ is smooth and strictly convex in $\Omega$, and $\nabla^2u_\Omega$ is positive definite, having determinant $1$. Hence, as in the proof of Lemma \ref{lem:exact}, for $m<s<0$ the boundary $\{u_\Omega=s\}\Subset\Omega$ of $\Omega_s$ is a hypersurface; here it is smooth, since $u_\Omega$ is, and it has positive curvatures, since $\nabla^2u_\Omega$ is positive definite. Thus $\Omega_s$ is smooth and uniformly convex, and all level sets of $u_\Omega$ have zero measure. Consequently $\mu$ is continuous, and it is strictly increasing since every $\{s_1<u_\Omega<s_2\}$ is a nonempty open set. Since $u_\Omega-s$ solves \eqref{eq:torsion} in $\Omega_s$, uniqueness and Cavalieri principle give \eqref{eq:tau}. Finally, \eqref{eq:torsionspeed} is Lemma \ref{lem:exact} for $u=u_\Omega$, since $M_{u_\Omega}(\{u_\Omega<s\})=|\Omega_s|=\mu(s)$.}
\end{proof}
 
\section{The desymmetrization procedure}\label{sec:transplant}
From now on we denote by $B=B_\Omega=B_R$. {Recall that $T(B)=T(\Omega)$}. The torsional rigidity of the level sets of $u_B$ is
\[
\tau_B(\vartheta)=\int_{m_B}^{\vartheta}\mu_B(r)\dd r
=\frac{\omega_N}{N+2}(R^2+2\vartheta)^{(N+2)/2}.
\]
If $\tau$ is defined as in Proposition \ref{prop:c1}, both $\tau$ and $\tau_B$ increase from $0$ to $T(\Omega)$. {Thus, for $m\le s\le0$, we define $S(s)\in[m_B,0]$ as the level of $u_B$ whose sublevel set has the same torsional rigidity as $\Omega_s$:
\begin{equation*}
\tau(s)=T(\Omega_s)=T(\{u_B<S(s)\})=\tau_B(S(s)),
\end{equation*}
that is, $S=\tau_B^{-1}\circ\tau$.}
\begin{lemma}\label{lem:S} %[The level map]
The map $S:[m,0]\to[m_B,0]$ is a continuous increasing bijection, is $C^1$ in $(m,0)$, and satisfies
\begin{equation}\label{eq:Sprime}
\mu(s)=\mu_B(S(s))S'(s),
\qquad 0<S'(s)\le1\quad(m<s<0).
\end{equation}
Moreover, $S'(s)=1$ if and only if $\Omega_s$ is an ellipsoid.
\end{lemma}
 
\begin{proof}
Proposition {\ref{prop:c1}} ensures that $\tau$ and $\tau_B$, and hence $S$, are $C^1$ bijections, and differentiating $\tau_B(S(s))=\tau(s)$ gives the identity \eqref{eq:Sprime} and $S'>0$.
The sets $\Omega_s$ and $\{u_B<S(s)\}$ have the same torsional rigidity. Applying {\eqref{eq:SV}} to the smooth uniformly convex set $\Omega_s$, we have $\mu(s)\le\mu_B(S(s))$, with equality just for ellipsoids. This proves $S'(s)\le 1$ with equality if and only if $\Omega_s$ is an ellipsoid.
\end{proof} 
For an increasing profile $g\in C^1([m,0])$ with $g(0)=0$, define
\begin{equation}\label{eq:I}
\I(g)=\int_m^0 g'(s)^{N+1}\mu(s)\dd s.
\end{equation}
\noindent In the particular case in which the set $\Omega$ is the ball $B$ and the function $g$ is the change of variable $\varphi$  defined in  Lemma \ref{lem:ball}, the profile functional $\I(\varphi)$ coincides with $\mathcal{E}_B(\varphi(u_B))$.
We stress that in the definition \eqref{eq:I} we are not imposing any convexity on $g${, nor on $g(u_\Omega)$. If $g(u_\Omega)$ happens to be convex, then
\[
\I(g)=\mathcal{E}_\Omega(g(u_\Omega)).
\]
This holds, for instance, when $g$ is also convex, but in other cases, too: for $\Omega=B$ and $g=\varphi$, it is \eqref{eq:ballenergy}, although $\varphi$ is concave (see Remark \ref{rem:convex}).
To prove the identity, note that the sublevel sets of $g(u_\Omega)$ are those of $u_\Omega$, so that $h_{g(u_\Omega)}(\xi,t)=H(\xi,g^{-1}(t))$ and, by \eqref{eq:torsionspeed}, $D^-_th_{g(u_\Omega)}(\xi,g(s))=\big(g'(s)\gamma_s(\xi)\big)^{-1}$ whenever $g'(s)>0$. Hence \eqref{eq:Ebound}, the change of variable $t=g(s)$ and \eqref{eq:torsionspeed} give
\begin{align*}
\E_\Omega(g(u_\Omega))&=\frac1N\int_{\Sph}\int_m^0\big(g'(s)\gamma_s(\xi)\big)^Ng'(s)\dd s\dd\Hn(\xi)\\
&=\int_m^0g'(s)^{N+1}\mu(s)\dd s=\I(g),
\end{align*}
the critical values of $g$ being a null set.}
 
{In the next lemma, which is the key point in the proof of Theorem \ref{thm:q}, we transplant profiles from $B$ to $\Omega$, preserving the profile functional and increasing the $L^q$ norms.}
 
\begin{lemma}\label{lem:transport}
Let $\varphi\in C^1([m_B,0])$, with $\varphi(0)=0$ and $\varphi'>0$ on $[m_B,0]$.
Then the function {$g\in C^1([m,0])$ defined by $g'=\varphi'\circ S$ and $g(0)=0$ satisfies $g'>0$ and}
\begin{align}
&\I(g)=\int_{m_B}^0\varphi'(\vartheta)^{N+1}\mu_B(\vartheta)\dd\vartheta,\label{eq:transportenergy}\\[1ex]
&|g(s)|\ge|\varphi(S(s))|,\label{eq:transportpoint}\\[1ex]
&\|g(u_\Omega)\|_{L^q(\Omega)}
\ge\|\varphi(u_B)\|_{L^q(B)}, 
\qquad \text{ for }1\le q\le\infty.\label{eq:transportnorm}
\end{align}
If equality holds in \eqref{eq:transportnorm} for some $1<q\le\infty$, then $S'\equiv1$ on $(m,0)$.
\end{lemma}
 
\begin{proof}
{Since $S$ is a continuous increasing bijection of $[m,0]$ onto $[m_B,0]$, $g'=\varphi'\circ S$ is continuous and positive on $[m,0]$.}
Using \eqref{eq:Sprime} and performing the change of variables $\vartheta=S(s)$ in \eqref{eq:I}, we have
\[
\I(g)=\int_m^0\varphi'(S(s))^{N+1}\mu_B(S(s))S'(s)\dd s,
\]
which is \eqref{eq:transportenergy}. %{Here and below, since $S$ is $C^1$ only in $(m,0)$, the changes of variable are first made on compact subintervals of $(m,0)$ and then extended by monotone convergence.}
 
Since both $g$ and $\varphi$ vanish at $0$ and $0<S'\le1$, we have
\begin{equation}\label{eq:gap}
|g(s)|-|\varphi(S(s))|
=\int_s^0\varphi'(S(r))(1-S'(r))\dd r\ge0.
\end{equation}
This proves \eqref{eq:transportpoint}.
 
\noindent For $q<\infty$, the layer-cake integration gives
\begin{equation*}%\label{eq:normlayer}
\int_\Omega|g(u_\Omega)|^q\dd x
=q\int_m^0|g(s)|^{q-1}g'(s)\mu(s)\dd s.
\end{equation*}
If we use $g'=\varphi'\circ S$, \eqref{eq:gap}, and apply \eqref{eq:Sprime}, we have
\begin{align*}
\int_\Omega|g(u_\Omega)|^q\dd x
&\ge q\int_m^0|\varphi(S(s))|^{q-1}\varphi'(S(s))\mu_B(S(s))S'(s)\dd s\\
&=q\int_{m_B}^0|\varphi(\vartheta)|^{q-1}\varphi'(\vartheta)\mu_B(\vartheta)\dd\vartheta\\
&=\int_B|\varphi(u_B)|^q\dd x.
\end{align*}
For $1<q<\infty$, equality in \eqref{eq:transportnorm} forces $|g|=|\varphi\circ S|$ at every interior level, hence by \eqref{eq:gap},  $S'=1$.\\
For $q=\infty$, use \eqref{eq:transportpoint} at $s=m$. Equality makes the integral \eqref{eq:gap} equal to zero, so again $S'\equiv1$.
\end{proof}

\section{Convexification without increasing the energy bound}\label{sec:convex}
 
The motivation of this section is the following. As $g$ is increasing, the function $g(u_\Omega)$ has convex sublevel sets, but it need not be a convex function. The missing property is concavity of their support functions in the level variable. We impose such a property by taking the least concave majorant in each direction.

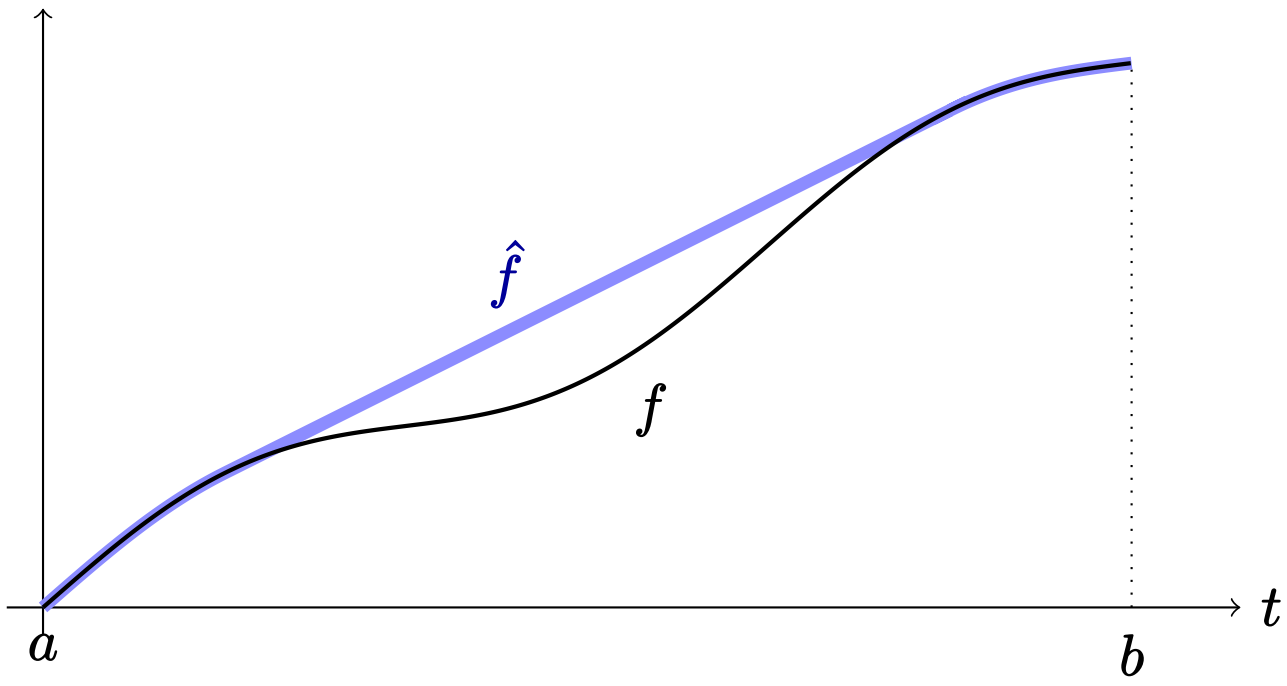
\begin{figure}[tbp]
\centering
\begin{tikzpicture}[xscale=1.2,yscale=0.9]
\draw[->] (-0.2,0) -- (6.6,0) node[right] {$t$};
\draw[->] (0,-0.2) -- (0,4.4);
\node[below] at (0,-0.05) {$a$};
\node[below] at (6,-0.05) {$b$};
\draw[dotted] (6,0) -- (6,4);
\draw[line width=2.4pt,blue!45] plot[domain=0:0.16667,samples=40,smooth,variable=\t] ({6*\t},{4*(\t+0.08*sin(540*\t))}) -- (5,3.65333) -- plot[domain=0.83333:1,samples=40,smooth,variable=\t] ({6*\t},{4*(\t+0.08*sin(540*\t))});
\draw[thick,black] plot[domain=0:1,samples=240,smooth,variable=\t] ({6*\t},{4*(\t+0.08*sin(540*\t))});
\node[blue!60!black] at (2.55,2.45) {$\hat f$};
\node at (3.35,1.45) {$f$};
\end{tikzpicture}
\caption{An increasing function $f$ and its least concave majorant $\hat f$.}
\label{fig:majorant}
\end{figure}

\medskip
Let $f$ be a continuous function on a closed interval $[a,b]$. Then its \emph{least concave majorant} is defined by
\begin{equation*}
    \hat f(x)=\inf \{h(x): h\ge f,\, h\text{ concave}\}\quad\text{for }x\in[a,b].
\end{equation*}
In the next result we collect some properties of the least concave majorant (for the proof see \cite{FKS17}*{Lemma 1 and Lemma 2}).
\begin{lemma}\label{lemmaFKS17}
Let $f\in C([a,b])\cap C^1((a,b))$, and let $\hat f$ be its
least concave majorant on $[a,b]$. Then
\[
\hat f\in C([a,b])\cap C^1((a,b)),
\qquad
\hat f(a)=f(a),\quad \hat f(b)=f(b).
\]
Moreover, setting
\[
Z:=\{t\in[a,b]:\hat f(t)=f(t)\},
\]
we have $\hat f'(t)=f'(t)$ for every $t\in Z\cap(a,b)$.
On each connected component $(\alpha,\beta)$ of $[a,b]\setminus Z$,
the function $\hat f$ is affine, with
\[
\hat f'(t)=\frac{f(\beta)-f(\alpha)}{\beta-\alpha},
\qquad t\in(\alpha,\beta).
\]
\end{lemma}
We make use of the previous result to prove the following lemma.
\begin{lemma}\label{lem:majorant}
Let $f\in C([a,b])\cap C^1((a,b))$ with $f'>0$. Its least concave majorant $\hat f$ is continuous and strictly increasing on $[a,b]$, agrees with $f$ at the endpoints, and has $D^+\hat f>0$ in $(a,b)$. Moreover, For every convex function $\Psi:(0,\infty)\to[0,\infty)$,
\begin{equation}\label{eq:jensen}
\int_a^b\Psi(\hat f'(t))\dd t
\le\int_a^b\Psi(f'(t))\dd t.
\end{equation}
\end{lemma}
\begin{proof}
Set
\[
Z:=\{t\in[a,b]:\hat f(t)=f(t)\},
\]
and write its complement as the union of its pairwise disjoint
connected components,
\[
[a,b]\setminus Z=\bigcup_j(\alpha_j,\beta_j).
\]
By Lemma \ref{lemmaFKS17}, $\hat f'=f'$ on $Z\cap(a,b)$ (see Figure \ref{fig:majorant}), whereas
\[
\hat f'(t)={\kappa_j}:=
\frac{f(\beta_j)-f(\alpha_j)}{\beta_j-\alpha_j},
\qquad t\in(\alpha_j,\beta_j).
\]
Since $f'>0$, the function $f$ is strictly increasing on $[a,b]$,
so that ${\kappa_j}>0$ for every $j$. Thus $\hat f'>0$ throughout $(a,b)$.
Consequently, $\hat f$ is strictly increasing on $[a,b]$ and
$D^+\hat f=\hat f'>0$ in $(a,b)$.
To prove the integral inequality, first observe that
%\[
%f(v)-f(u)=\int_u^v f'(t)\,\mathrm{d}t,
%\qquad a\le u<v\le b.
%\]
%In particular,
\[
{\kappa_j}=\frac{1}{\beta_j-\alpha_j}
\int_{\alpha_j}^{\beta_j}f'(t)\,\mathrm{d}t.
\]
Hence, for every convex function $\Psi:(0,\infty)\to[0,\infty)$,
Jensen's inequality yields
\[
\begin{aligned}
\int_{\alpha_j}^{\beta_j}\Psi(\hat f'(t))\,\mathrm{d}t
=(\beta_j-\alpha_j)\Psi({\kappa_j})
\le
\int_{\alpha_j}^{\beta_j}\Psi(f'(t))\,\mathrm{d}t.
\end{aligned}
\]
On $Z\cap(a,b)$ the two integrands coincide. Summing over the
components and adding the integral over $Z\cap(a,b)$ proves
\[
\int_a^b\Psi(\hat f'(t))\,\mathrm{d}t
\le
\int_a^b\Psi(f'(t))\,\mathrm{d}t.
\]
Since $\Psi$ is nonnegative, all integrals and the countable sum
are well defined in $[0,\infty]$.
\end{proof}
 
We are now in position to build the convex function $\tilde v$ that will be an admissible test function for proving Theorem \ref{thm:q}.
\begin{proposition}\label{prop:convex}
Let $\Omega$ be a bounded open convex set and let $g\in C^1([m,0])$, with $g(0)=0$ and $g'>0$ on $[m,0]$. Then, there exists a function $\tilde v\in\A(\Omega)$ such that
\begin{equation}\label{eq:convexification}
\tilde v\le g(u_\Omega),\qquad
\E_\Omega(\tilde v)\le\I(g).
\end{equation}
Consequently, for every $1\le q\le\infty$,
\begin{equation}\label{eq:test}
\Lambda_q(\Omega)
\le\frac{\I(g)}{\|g(u_\Omega)\|_{L^q(\Omega)}^{N+1}}.
\end{equation}
\end{proposition}
\begin{proof}
    Recall that $m=\min_{\Omega} u_\Omega=u_{\Omega}(x_0)$. We set
    \begin{equation*}
        L_t=\{x\in\overline\Omega:g(u_\Omega)\leq t\},\;\eta(\xi,t)=H(\xi,g^{-1}(t))\quad\text{for }t\in[g(m),0].
    \end{equation*}
    We observe that $L_{g(m)}=\{x_0\}$ and $L_0=\overline{\Omega}$. From \eqref{eq:torsionspeed} we get
    \begin{equation}\label{eq:etaspeed}
        \partial_t\eta(\xi,t)=\frac{1}{g'(g^{-1}(t))\gamma_{g^{-1}(t)}(\xi)}>0.
    \end{equation}
    For each $\xi\in\R^N$, let $\hat \eta(\xi,\,\cdot\,)$ be the least concave majorant of $\eta(\xi,\,\cdot\,)$ on $[g(m),0]$.\\
    \emph{1. The majorants $\hat \eta(\xi,\,\cdot\,)$ are still support functions.} We have that $\hat \eta(\xi,\,\cdot\,)$ is positive homogeneous from the definition. Since $\eta(\xi,\,\cdot\,)$ is a support function, by sublinearity we have
    \begin{equation*}
        \eta(\xi+\zeta,\,\cdot\,)\leq\eta(\xi,\,\cdot\,)+\eta(\zeta,\,\cdot\,)\leq\hat\eta(\xi,\,\cdot\,)+\hat\eta(\zeta,\,\cdot\,),
    \end{equation*}
    where the last inequality follows by the definition of $\hat\eta(\xi,\,\cdot\,)$. Since $\hat\eta(\xi,\,\cdot\,)+\hat\eta(\zeta,\,\cdot\,)$ is concave, we have found a concave majorant of $\eta(\xi+\zeta,\,\cdot\,)$, but $\hat\eta$ is the least one, then
    \begin{equation*}
        \hat\eta(\xi+\zeta,\,\cdot\,)\leq\hat\eta(\xi,\,\cdot\,)+\hat\eta(\zeta,\,\cdot\,).
    \end{equation*}
    Theorem \ref{S1} ensures that $\hat\eta(\,\cdot\,,t)$ is the support function of a compact convex set $\hat L_t$. Moreover, Lemma~\ref{lem:majorant} gives
    \begin{equation*}
        L_t\subseteq\hat L_t,\qquad
        \hat L_{{g(m)}}=\{x_0\},\qquad \hat L_0=\overline\Omega,
    \end{equation*}
and the sets $\hat L_t$ increase with $t$. Concavity in $t$ gives the stronger inclusion
\begin{equation}\label{eq:mink}
\theta\hat L_r+(1-\theta)\hat L_t
\subseteq\hat L_{\theta r+(1-\theta)t},\qquad 0\le\theta\le1.
\end{equation}
For $t<0$, the strict increasing property of the sets $\hat L_t$ gives
$\hat\eta(\xi,t)<h_{\overline\Omega}(\xi)$ for every $\xi\in\Sph$.
{Both sides are continuous in $\xi$, so the difference has a positive minimum on $\Sph$; by Section \ref{Support functions},}
{h}ence $\hat L_t\subset\Omega$.\\
\emph{2. Recover the function from its sublevel sets.} Define
\begin{equation*}
    \tilde v(x)=\min\{t\in[g(m),0]:x\in\hat L_t\}\quad \text{for } x\in\overline\Omega.
\end{equation*}
We observe that, since the set contains $0$ and is closed by continuity of each support function in $t$, the minimum in the previous definition exists. Moreover, since the family is increasing, we have
$\{\tilde v\le t\}=\hat L_t$. From the inclusion \eqref{eq:mink} we get the convexity of $\tilde v$, and $L_t\subseteq\hat L_t$ gives $\tilde v\le g(u_\Omega)$.
Also $\tilde v(x_0)={g(m)}<0$ and $\tilde v=0$ on $\partial\Omega$ {(since $\hat L_t\subset\Omega$ for $t<0$)}. From the convexity we get $\tilde v\in C(\Omega)$. At the boundary, for any $t\in(g(m),0)$, the compact set $\hat L_t$ lies inside $\Omega$, while {$t<\tilde v\leq 0$ in $\overline\Omega\setminus\hat L_t$, which is a relatively open neighbourhood of $\partial\Omega$}. Thus $\tilde v$ is continuous in $\overline{\Omega}$ and $\tilde v\in\A(\Omega)$.\\
\emph{3. Estimate the energy.} We need to prove \eqref{eq:convexification}, then \eqref{eq:test} follows directly. {Since $\{\tilde v\le t\}=\hat L_t$, we have $h_{\tilde v}=\hat\eta$ and $\min\tilde v=g(m)$; moreover $\hat\eta(\xi,\cdot)\in C^1((g(m),0))$ by Lemma \ref{lemmaFKS17}, so that $D^-_t\hat\eta=\partial_t\hat\eta$.} Using \eqref{eq:Ebound}, \eqref{eq:jensen} {with $\Psi(z)=z^{-N}$}, \eqref{eq:etaspeed}, then applying Cavalieri principle and \eqref{eq:torsionspeed}, we can estimate the Monge--Ampère {energy} of $\tilde v$:
\begin{equation*}
    \begin{split}
        \E_\Omega(\tilde v)
        &\le\frac1N\int_{\Sph}\int_{g(m)}^0
        (\partial_t\hat\eta(\xi,t))^{-N}\dd t\dd\Hn(\xi)\\
        &\le\frac1N\int_{\Sph}\int_{g(m)}^0
        (\partial_t\eta(\xi,t))^{-N}\dd t\dd\Hn(\xi)\\
        &=\frac{1}{N}\int_{\mathbb{S}^{N-1}}\int_{g(m)}^0 g'(g^{-1}(t))^N\gamma_{g^{-1}(t)}(\xi)^N\,dt\,d\mathcal{H}^{N-1}(\xi)\\
        &=\frac{1}{N}\int_{g(m)}^0 g'(g^{-1}(t))^N\int_{\mathbb{S}^{N-1}}\gamma_{g^{-1}(t)}(\xi)^N\,d\mathcal{H}^{N-1}(\xi)\,dt\\
        &=\int_{g(m)}^0g'(g^{-1}(t))^N\mu(g^{-1}(t))\,dt={\I(g)},
    \end{split}
\end{equation*}
where in the last equality we have used the change of variable $t=g(s)$ and \eqref{eq:I}. Finally,
$\tilde v\le g(u_\Omega)\le0$ implies
$\|\tilde v\|_{L^q}\ge\|g(u_\Omega)\|_{L^q}$, proving \eqref{eq:convexification} and then \eqref{eq:test}.
\end{proof}
\begin{remark}\label{rem:convex}
{Let us explain why the convexification is necessary. Since $u_\Omega$ is convex, $g(u_\Omega)$ is convex whenever $g$ is convex and increasing. However, the function $g$ which will be used in the proof of Theorem \ref{thm:q} is concave. Indeed, writing $U(x)=w(|x|)$ as in the proof of Lemma \ref{lem:ball}, \eqref{eq:radial} gives
\begin{multline*}
\varphi'(\vartheta)^N=\Big(\frac{w'(r)}{r}\Big)^N=\Lambda_q(B_R)\,\frac{N}{r^N}\int_0^r t^{N-1}\big(-w(t)\big)^{q-1}\dd t,\\
 r=\sqrt{R^2+2\vartheta},
\end{multline*}
that is, $\varphi'(\vartheta)^N$ is the mean value of $\Lambda_q(B_R)|U|^{q-1}$ on $B_r$. Since $|U|$ is radially nonincreasing, $\varphi'$ is nonincreasing, and so is $g'=\varphi'\circ S$. For a concave $g$, the Hessian
\[
\nabla^2\big(g(u_\Omega)\big)=g'(u_\Omega)\,\nabla^2u_\Omega+g''(u_\Omega)\,\nabla u_\Omega\otimes \nabla u_\Omega
\]
need not be positive semidefinite: in the direction of $\nabla u_\Omega$ it is nonnegative if and only if $g'(u_\Omega)\langle \nabla^2u_\Omega \nabla u_\Omega,\nabla u_\Omega\rangle+g''(u_\Omega)|\nabla u_\Omega|^4\ge0$. On the ball, $\varphi(u_B)=U$ is convex, but in general convexity can fail, even when all the sublevel sets are balls.
% For instance, on $B_1$ take $g(s)=(1-e^{-ks})/k$ with $k>1$, which is increasing and concave: the radial profile of $g(u_{B_1})$ has second derivative
%\[
%e^{k(1-r^2)/2}(1-kr^2),
%\]
%which is negative for $r>k^{-1/2}$. 
Finally, we observe that the convexified function $\tilde v$ need not be of class $C^2$: an interval where a majorant $\hat\eta(\xi,\cdot)$ is affine produces a loss of strict convexity. This is why we work with the variational characterization on the whole class $\A(\Omega)$.
}
\end{remark}
\section{Proof of the main results}\label{sec:conclusion}
We are now in position to prove Theorem~\ref{thm:q}; Theorem~\ref{thm:KJ} then follows by taking $q=N+1$.
\begin{proof}[Proof of Theorem \ref{thm:q}]
    We start with the case $q<+\infty$. Consider the radial extremal $U=\varphi(u_B)$ given in Lemma \ref{lem:ball}. We recall that, if $g$ is the function given in Lemma \ref{lem:transport}, then
    \begin{equation*}
        \I(g)=\E_B(U),\quad \|g(u_\Omega)\|_{L^q(\Omega)}\geq \|U\|_{L^q(B)}.
    \end{equation*}
    Then using \eqref{eq:test} and the latter we have
    \begin{equation*}
        \Lambda_q(\Omega)\leq\frac{\I(g)}{\|g(u_\Omega)\|_{L^q(\Omega)}^{N+1}}\leq\frac{\E_B(U)}{\|U\|_{L^q(B)}^{N+1}}=\Lambda_q(B),
    \end{equation*}
    where the last equality follows from Lemma \ref{lem:ball}. This proves the inequality for every $q>1$ finite.\\
    If equality holds, then {all the inequalities above are equalities, so that $\|g(u_\Omega)\|_{L^q(\Omega)}=\|U\|_{L^q(B)}$, and} from Lemma \ref{lem:transport} we have $S'\equiv1$ and then $\Omega_s$, $s\in(m,0)$, is an ellipsoid from Lemma \ref{lem:S}. Since $\overline{\Omega_s}$ is an increasing {family} of convex bodies, it {converges} in Hausdorff to the closure of its union $\overline{\Omega}$ (see Section \ref{Support functions}). The fact that the limit is an ellipsoid is immediate, indeed {let $s_j\uparrow0$ and write $\overline{\Omega_{s_j}}=b_j+A_j\overline{B_1}$, with $A_j$ symmetric and positive definite. Since $\Omega$ is bounded, $b_j$ and $A_j$ are bounded, so that, up to a subsequence, $b_j\to b$ and $A_j\to A$, with $A$ symmetric and positive semidefinite. Then $\overline{\Omega}=b+A\overline{B_1}$, and since $\Omega$ has nonempty interior, $A$ is invertible. Hence $\Omega$ is an ellipsoid.} Conversely, all ellipsoids give equality by the affine invariance in Proposition \ref{prop:var}.\\
    Let now $q=+\infty$. Passing to the limit for $q\rightarrow+\infty$ in the inequality just proved and using \eqref{eq:qlimit}, we get the result. To prove rigidity, assume that $\Omega$ is not an ellipsoid. Then from what we have proved $S'$ is not identically $1$. Let $R>0$ be the radius of $B_\Omega$ and approximate the cone function given in \eqref{eq:ballinfty} with the following smooth strictly convex functions
    \begin{equation*}
        U_\varepsilon(x)=\sqrt{|x|^2+\varepsilon}-\sqrt{R^2+\varepsilon}\quad \text{for }\varepsilon>0.
    \end{equation*}
    Consider $U_\varepsilon=\varphi_\varepsilon(u_B)$, then
    \begin{equation*}
        \varphi_\varepsilon'(\vartheta)
        =\frac1{\sqrt{R^2+2\vartheta+\varepsilon}},
        \quad \|U_\varepsilon\|_\infty={-U_\varepsilon(0)}=\sqrt{R^2+\varepsilon}-\sqrt\varepsilon{\longrightarrow R}.
    \end{equation*}
    From Lemma \ref{lem:transport} we have
    \begin{equation*}
        g_\varepsilon(s)=-\int_s^0{\varphi_\varepsilon'}(S(r))\,dr=-\int_s^0\frac1{\sqrt{R^2+2S(r)+\varepsilon}}\,dr.
    \end{equation*}
    Moreover, since $S(0)=0$ and {$S(m)=m_B=-R^2/2$}, we have
    \begin{equation*}
        \int_m^0\frac{S'(r)}{\sqrt{R^2+2S(r)+\varepsilon}}{\dd r=\int_{m_B}^0\varphi_\varepsilon'(\vartheta)\dd\vartheta=}\|U_\varepsilon\|_{L^\infty(B_\Omega)}.
    \end{equation*}
    Then
    \begin{equation*}
        |g_\varepsilon(m)|-\|U_\varepsilon\|_{L^\infty(B_\Omega)}=\int_m^0\frac{1-S'(r)}{\sqrt{R^2+2S(r)+\varepsilon}}\dd r.
    \end{equation*}
    Since $S'<1$ on some compact interior interval {(by continuity of $S'$ in $(m,0)$), and the denominator is bounded by $\sqrt{R^2+1}$ for $\varepsilon\le1$}, this integral is bounded below by a fixed $\delta>0$ for all sufficiently small $\varepsilon$. Also, by \eqref{eq:radialenergy} and dominated convergence, we have
    \begin{equation*}
        \E_B(U_\varepsilon)=\omega_N\int_0^R\left(\frac{r}{\sqrt{r^2+\varepsilon}}\right)^{N+1}\dd r
        \rightarrow\omega_N R.
    \end{equation*}
    From Lemma \ref{lem:transport} {(which applies, since $\varphi_\varepsilon\in C^1([m_B,0])$, $\varphi_\varepsilon(0)=0$ and $\varphi_\varepsilon'>0$)} and Proposition \ref{prop:convex} {with $q=\infty$, recalling that $\|g_\varepsilon(u_\Omega)\|_{L^\infty(\Omega)}=|g_\varepsilon(m)|$}, we get
    \begin{equation*}
        \Lambda_\infty(\Omega)\le\frac{\E_B(U_\varepsilon)}{|g_\varepsilon(m)|^{N+1}}\le\frac{\E_B(U_\varepsilon)}{(\|U_\varepsilon\|_{L^\infty(B_\Omega)}+\delta)^{N+1}},
    \end{equation*}
    and, passing to the limit
    \begin{equation*}
        \Lambda_\infty(\Omega)\le\frac{\omega_N R}{(R+\delta)^{N+1}}<\frac{\omega_N}{R^N}=\Lambda_\infty(B_\Omega).
    \end{equation*}
    Thus equality forces $\Omega$ to be an ellipsoid. Conversely, ellipsoids give equality by affine invariance, now with $\beta_\infty=N/(N+2)$.
\end{proof}
 
{
We conclude this section by showing that Theorem \ref{thm:q} extends \eqref{GhilliSalani} to every $1<q\le\infty$, and that for $q=N+1$ it improves the reverse Faber--Krahn inequality of \cite{BNT09}.
\begin{corollary}\label{cor:GS}
Let $\Omega$ be a bounded open convex set and $1<q\le\infty$. Then $|\Omega|\le|B_\Omega|$ and
\begin{equation}\label{eq:GSextended}
\Lambda_q(\Omega)\le\Lambda_q(B_\Omega)\le\Lambda_q(\Omega^\sharp).
\end{equation}
Equality between the first and the last term holds if and only if $\Omega$ is an ellipsoid. In particular, $\sigma_1(\Omega)\le\sigma_1(B_\Omega)\le\sigma_1(\Omega^\sharp)$.
\end{corollary}
\begin{proof}
Letting $s\nearrow0$ in $\mu(s)\le\mu_B(S(s))$ (see Lemma \ref{lem:S}) we get $|\Omega|\le|B_\Omega|$, that is $\Omega^\sharp\subseteq B_\Omega$. We stress that this is just Theorem \ref{fact:BNT}, applied to the smooth sets $\Omega_s$ and extended to $\Omega$ by approximation from inside; no new isoperimetric information is obtained here. By \eqref{eq:affineLambda} with $\Phi(x)=rx$, we have $\Lambda_q(B_r)=r^{-N\left(1+\frac{N+1}{q}\right)}\Lambda_q(B_1)$, which is decreasing in $r$, and therefore $\Lambda_q(B_\Omega)\le\Lambda_q(\Omega^\sharp)$. The first inequality in \eqref{eq:GSextended} is Theorem \ref{thm:q}. If equality holds between the first and the last term, then $\Lambda_q(\Omega)=\Lambda_q(B_\Omega)$ and $\Omega$ is an ellipsoid by Theorem \ref{thm:q}. Conversely, if $\Omega$ is an ellipsoid, then $\Omega=\Phi(\Omega^\sharp)$ with $|\det D\Phi|=1$, and the equality follows from \eqref{eq:affineLambda}.
\end{proof}
Since $\Lambda_q(\mathcal E(\Omega))=\Lambda_q(\Omega^\sharp)$ by \eqref{eq:affineLambda}, Corollary \ref{cor:GS} gives \eqref{GhilliSalani} for every $1<q\le\infty$.
}

\subsection*{Acknowledgments}
This work has been partially supported by Gruppo Nazionale per l'Analisi Matematica, la Probabilit\`a e le loro Applicazioni (GNAMPA) of the Istituto Nazionale di Alta Matematica (INdAM).

\subsection*{AI Usage Declaration}
The authors conceived and developed all the results and proofs in this paper. Claude (Anthropic) was used as an AI assistant to discuss proof strategies, assist in checking technical steps and help draft the text. The authors retain full responsibility for the correctness and content of the final manuscript.

%\subsection*{Data availability}
%No datasets were generated or analysed during this study.

\end{document}